\documentclass[12pt]{amsart}
\usepackage{iftex}
\ifPDFTeX
  \usepackage[T1]{fontenc}
\fi
\usepackage{lmodern}
\usepackage[letterpaper,margin=1in]{geometry}
\usepackage{amsmath,amssymb,mathtools,booktabs,tikz}
\usetikzlibrary{arrows.meta}
\usepackage[expansion=false]{microtype}
\usepackage{flafter}
\usepackage[backend=biber,style=numeric,sorting=nyt,sortcites=true,giveninits=true,
  maxbibnames=99,doi=false,url=false,isbn=false]{biblatex}
\DeclareDelimFormat[bib]{multinamedelim}{\addcomma\space}
\DeclareDelimFormat[bib]{finalnamedelim}{\addcomma\space}
\DeclareFieldFormat{labelnumberwidth}{#1\adddot}
\DeclareFieldFormat{refplain}{#1}
\DeclareFieldFormat{refvolume}{\mkbibbold{#1}}
\DeclareFieldFormat{refarticleid}{Paper No.\addspace#1}
\DeclareFieldFormat{refarxiv}{arXiv:#1}
\newbibmacro*{ref:head}{%
  \printnames[family-given]{author}\setunit{\addcolon\space}%
  \printfield[refplain]{title}\setunit{\addperiod\space}}
\newbibmacro*{ref:year}{\setunit{\addspace}\printfield[parens]{year}\finentry}
\newbibmacro*{ref:imprint}{%
  \printlist{publisher}\setunit*{\addcomma\space}\printlist{location}}
\DeclareBibliographyDriver{article}{%
  \usebibmacro{ref:head}%
  \iffieldundef{shortjournal}{\printfield[refplain]{journaltitle}}{\printfield[refplain]{shortjournal}}%
  \setunit{\addspace}\printfield[refvolume]{volume}%
  \printfield[parens]{number}\setunit{\addcomma\space}%
  \iffieldundef{pages}{\printfield[refarticleid]{eid}}{\printfield[refplain]{pages}}%
  \usebibmacro{ref:year}}
\DeclareBibliographyDriver{book}{%
  \usebibmacro{ref:head}\usebibmacro{ref:imprint}\usebibmacro{ref:year}}
\DeclareBibliographyDriver{incollection}{%
  \usebibmacro{ref:head}\printtext{In\addcolon}\setunit{\addspace}%
  \ifnameundef{editor}{}{\printnames[family-given]{editor}\setunit{\addspace}%
    \printtext[parens]{\bibstring{editors}}\setunit{\addspace}}%
  \printfield[refplain]{booktitle}\setunit{\addcomma\space}\printfield{pages}%
  \newunit\usebibmacro{ref:imprint}\usebibmacro{ref:year}}
\DeclareBibliographyAlias{inproceedings}{incollection}
\DeclareBibliographyDriver{misc}{%
  \usebibmacro{ref:head}%
  \ifboolexpr{test {\iffieldequalstr{eprinttype}{arxiv}} or test {\iffieldequalstr{eprinttype}{arXiv}}}
    {\printfield[refarxiv]{eprint}\finentry}
    {\printfield{howpublished}\setunit{\addcomma\space}\printfield{note}\usebibmacro{ref:year}}}
\DeclareBibliographyDriver{online}{%
  \usebibmacro{ref:head}\setunit{\addspace}\printtext[parens]{\printdate}\finentry}
\usepackage[hyperfootnotes=false,hidelinks]{hyperref}
\hypersetup{pdftitle={On the Motzkin-Schmidt strip problem},
            pdfauthor={Krishnendu Bhowmick and Kurt Klement Gottwald}}
\definecolor{sfblue}{RGB}{34,83,115}
\definecolor{sfrust}{RGB}{155,64,32}
\definecolor{sfink}{RGB}{31,37,42}
\newtheorem{theorem}{Theorem}[section]
\newtheorem{problem}{Problem}
\newtheorem{conjecture}{Conjecture}
\newtheorem{lemma}[theorem]{Lemma}
\newtheorem{corollary}[theorem]{Corollary}
\newtheorem*{recalledtheorem}{\recalledtitle}
\newcommand{\repeattheorem}[2]{\begingroup
  \def\recalledtitle{Theorem~\ref{#1}}\begin{recalledtheorem}#2\end{recalledtheorem}\endgroup}
\numberwithin{equation}{section}
\begin{document}
\title[On the Motzkin--Schmidt strip problem]{On the Motzkin--Schmidt strip problem}
\author{Krishnendu Bhowmick}
\address{Krishnendu Bhowmick \\ TU Chemnitz, Germany.}
\email{krish.combi@gmail.com}
\author{Kurt Klement Gottwald}
\address{Kurt Klement Gottwald \\ TU Chemnitz, Germany.}
\email{kurt-klement.gottwald@mathematik.tu-chemnitz.de}
\date{}

\begin{abstract}
We construct a sequence of distinct points in the unit square such that
every strip containing three of the first $n$ points has width at least
$n^{-3/2+o(1)}$ as $n\to\infty$. The construction uses two quadratic
corrections in a digit expansion. We combine the finite sets into one
sequence by separating the directions of chords at different scales.
As a consequence, we obtain a set of $N^{2/3-o(1)}$ points in
$\{0,\ldots,N\}^2$ with at most two points in every strip of width one.
\end{abstract}

\keywords{Motzkin--Schmidt strip problem, Heilbronn triangle problem, point configurations, Hausdorff dimension}
\subjclass[2020]{52C10, 52C15, 28A80}
\maketitle

\section{Introduction}\label{sec:intro}
Given $n$ points in the unit square, how close can we force a third
point to a line through two of them? Motzkin asked this question in
the early 1960s and W.~M.~Schmidt posed it independently some years
later \cite{Beck2002}.

A strip $S$ is the closed region between two parallel lines. Its width
$w(S)$ is the distance between the lines, which may be zero. For an
$n$-point set $P$ in the unit square and $3\le k\le n$, let
\[
  \Phi_k(P)=\min_{\substack{S\text{ a strip}\\ |P\cap S|\ge k}}w(S),
  \qquad
  \Phi_k(n)=\sup_{\substack{P\subset[0,1]^2\\ |P|=n}}\Phi_k(P).
\]
For any $k$ points the span of their projections onto a unit normal to
the strip is continuous in the normal. Minimize over the unit circle
and then over the $k$-point subsets of $P$. This gives the minimum above.
We write $\Phi(P)=\Phi_3(P)$ and $\Phi(n)=\Phi_3(n)$. All logarithms are
natural. We use $O$ and $\Omega$ for upper and lower bounds up to
constant factors, with subscripts indicating dependence on parameters.

Dividing the square into $\lfloor(n-1)/(k-1)\rfloor$ equal vertical
strips, we find one containing at least $k$ points. For $k=3$ this gives
$\Phi(n)\le (2+o(1))/n$. If the horizontal coordinates are equally
spaced from $0$ to $1$, every vertical strip containing three points
has width at least $2/(n-1)$. How much do we gain by allowing the
strip to turn? The following conjecture appears in
\cite[\S11.2, Conjecture~5]{BMP}.

\begin{conjecture}[Motzkin--Schmidt]\label{conj:strip}
For every $\varepsilon>0$ and all sufficiently large $n$, every set
of $n$ points in the unit square has three points in a strip of
width at most $\varepsilon/n$. Equivalently, $n\Phi(n)\to0$ as
$n\to\infty$, which we write as $\Phi(n)=o(1/n)$.
\end{conjecture}

In 1990 Beck \cite{Beck} proved the conjecture for sets with one point
in each open cell of an $m$ by $m$ grid in the unit square, where
$n=m^2$. In 2002 he announced the bound $O(1/(n(\log n)^{1/10}))$
for arbitrary point sets \cite{Beck2002}. Beck has since informed the
authors that his argument contained a gap that he was unable to close.
The unrestricted case also appears as Conjecture~1 of Cohen, Pohoata
and Zakharov \cite[\S7]{CPZ}.

\subsection{Main results}
A construction of Erd\H{o}s gives $\Phi(n)=\Omega(n^{-2})$
(see Section~\ref{subsec:heilbronn}). We gain almost $1/2$ in the
exponent. Moreover, the same sequence of points works for every $n$.

\newcommand{\sequenceStatement}{%
There is a sequence of distinct points $p_1,p_2,\ldots$ in the unit
square such that, for every $n\ge3$,
\[
 \Phi(\{p_1,\ldots,p_n\})\ge n^{-3/2}
          \exp\!\left(-O\!\left(\sqrt{\log n\,\log\log n}\right)\right).
\]
In particular, $\Phi(n)=\Omega_\varepsilon(n^{-3/2-\varepsilon})$ for
every $\varepsilon>0$.}
\begin{theorem}\label{thm:main}
\sequenceStatement
\end{theorem}

The construction starts with an integer grid. Moving each point
vertically by a quadratic function of its first coordinate bends every
nonvertical line into a parabola. A smaller horizontal displacement
takes care of the vertical lines. When we repeat this construction at
several scales, a later grid point could cancel an earlier displacement.
The difficulty arises when the leading terms of two chords from a
common point are parallel. In Section~\ref{sec:construction} we show that in the relevant
coefficient of the area determinant the grid contributes an integer
and the correction a nonintegral fraction with prime denominator.

In Section~\ref{sec:sequence} we combine the finite sets into one
sequence. The slope of a chord tells us in which block its endpoints
first separate. Finally, by rounding to the integer grid, we obtain
$N^{2/3-o(1)}$ points in $\{0,\ldots,N\}^2$ with at most two in every
strip of width one (Corollary~\ref{cor:grid}).

\subsection{Relation to Heilbronn's triangle problem}\label{subsec:heilbronn}
Another way to measure how close three points are to being collinear
is to consider the area of their triangle. This leads to Heilbronn's
problem \cite{Roth,CPZ,SmallTriangles}, which we state in the unit
square as in \cite[\S11.2, Problem~1]{BMP}.

\begin{problem}[Heilbronn, late 1940s]\label{prob:heilbronn}
For each integer $n\ge3$, let $H(n)$ be the supremum, over all
$n$-point sets in the unit square, of the least area of a triangle
formed by three distinct points of the set. Determine the asymptotic
order of $H(n)$ as $n\to\infty$.
\end{problem}

In 1951 Roth \cite{Roth} proved that $nH(n)\to0$. For a triangle $T$,
let $A(T)$ be its area, $L(T)$ the length of its longest side and
$w(T)$ the width of the narrowest strip containing it. We have
\[
                    w(T)=\frac{2A(T)}{L(T)}.
\]
For a collinear triple both sides vanish. Otherwise a strip parallel
to a longest side attains this width. For the reverse inequality, take
any strip of width $w$ containing $T$ and choose coordinates in which
it is horizontal. Order the vertices by their first coordinates, breaking
ties arbitrarily. The vertical line through the middle vertex meets the
segment joining the other two at distance at most $w$ from that vertex.
Twice the area is this distance times the horizontal span, so
$2A(T)\le wL(T)$.

Since $L(T)\le\sqrt2$ in the unit square, $\Phi(n)\ge\sqrt2\,H(n)$.
For example, choose a prime $n\le p<2n$ by Bertrand's postulate. In
the construction of Erd\H{o}s \cite{Roth,BhowmickRocheNewton} we take
the integer points $(i,i^2\bmod p)$ for $0\le i<p$, using the least
nonnegative residues. No three are collinear modulo $p$, since a line
meets the parabola in at most two points over the field of $p$ elements.
Thus the integer determinant giving twice the signed area of any triple
has absolute value at least one. Dividing both coordinates by $p$ and
keeping any $n$ points gives $\Phi(n)\ge 1/(4\sqrt2\,n^2)$.

Koml\'os, Pintz and Szemer\'edi \cite{KPS} proved that
$H(n)=\Omega((\log n)/n^2)$. The OpenAI preprint \cite{OpenAI}
gives $H(n)=\Omega(n^{-2+\varepsilon})$ for some $\varepsilon>0$.
Niedbala Giraudin \cite[Theorem~1.1]{Niedbala} gives the explicit value
$\varepsilon=1/177022$. Each of these bounds carries over to $\Phi(n)$.

For upper bounds the situation is different. A right isosceles triangle
with legs of length $s$ has area $s^2/2$ but width $s/\sqrt2$. Thus a
small area alone need not give a comparably small width. Koml\'os, Pintz
and Szemer\'edi \cite{KPSupper} proved $H(n)\le n^{-8/7+o(1)}$. Cohen,
Pohoata and Zakharov improved this first to $n^{-8/7-1/2000}$ \cite{CPZ}
and then to $n^{-7/6+o(1)}$ \cite{CPZIncidences}.

For $k\ge4$, Gajjala and Ravi \cite{GajjalaRavi} studied the least area
of the convex hull of $k$ points chosen from $n$ points in the unit
square. Lefmann obtained simultaneous lower bounds for several subset
sizes. We write $\operatorname{conv}Q$ for the convex hull of $Q$.

\begin{theorem}[Lefmann, 2008 {\cite{Lefmann}}]\label{thm:lefmann}
Fix an integer $k\ge3$. For every $n\ge k$, there is an $n$-point set
$P$ in the unit square such that for every $3\le j\le k$ and every
$j$-point subset $Q$ of $P$,
\[
   \operatorname{area}(\operatorname{conv}Q)
       =\Omega_k\!\left(\frac{(\log n)^{1/(j-2)}}{n^{(j-1)/(j-2)}}\right).
\]
\end{theorem}

If $Q$ lies in a strip of width $w$, then $\operatorname{conv}Q$ fits
in a rectangle of width $w$ and length at most $\sqrt2$, the diameter
of the unit square. Thus Theorem~\ref{thm:lefmann} gives the same order
of lower bound for $\Phi_j(P)$ for every $3\le j\le k$. In particular,
\[
 \Phi_4(n)=\Omega\!\left(\frac{\sqrt{\log n}}{n^{3/2}}\right).
\]

In connection with spherical harmonics, Bourgain \cite[p.~957]{VarjuBourgain}
asked how many points a strip of width $1/n$ must contain.
We return to this question in Section~\ref{sec:final-remarks}.

\smallskip
\noindent\textbf{Note added.}
After the first version of this paper appeared on arXiv, Romain Speciel
posted a proof of Conjecture~\ref{conj:strip}, namely that $\Phi(n)=o(1/n)$
\cite[Theorem~1]{Speciel2026}.

\section{Two quadratic corrections}\label{sec:construction}
\subsection{The finite construction}
We first prove the lower bound for a prescribed number of points.
The reader interested only in $\Phi(n)$ can stop at the end of this
section. We shall also keep track of the first position at which
two words differ. This will allow us to obtain a single sequence
in Section~\ref{sec:sequence}.

\begin{figure}[htbp]
\centering
\begin{tikzpicture}[x=1cm,y=1cm,>=Stealth,font=\small]
 \foreach \x/\lab in {0/i,3.8/{i+1},7.6/{i+2}}{
  \node[text=sfink] at (\x,.68) {Power $z^{\lab}$};
  \draw[fill=sfblue!4,draw=sfblue!35,rounded corners=3pt]
   (\x-1.42,.26) rectangle (\x+1.42,-1.23);
 }
 \node[anchor=east,text=sfink] at (-1.6,-.10) {First coordinate};
 \node[anchor=east,text=sfink] at (-1.6,-.88) {Second coordinate};
 \node[text=sfblue] (xx) at (0,-.10) {$x_i$};
 \node[text=sfrust] (yy) at (0,-.88) {$y_i$};
 \node[text=sfblue] (fx) at (3.8,-.88) {$f_i(x_i)$};
 \node[text=sfrust] (fy) at (7.6,-.10) {$f_i(y_i)$};
 \draw[sfblue,->,thick] (xx.east) to[out=0,in=180] (fx.west);
 \draw[sfrust,->,thick] (yy.south) .. controls (0,-2.25) and (7.6,-2.25) .. (fy.south);
\end{tikzpicture}
\caption{The contribution of one symbol before division by $4M$.
The first coordinate $x_i$ affects the second coordinate one position
later. The second coordinate $y_i$ affects the first coordinate two
positions later. The other symbols contribute their own terms to the
same columns.}\label{fig:delays}
\end{figure}
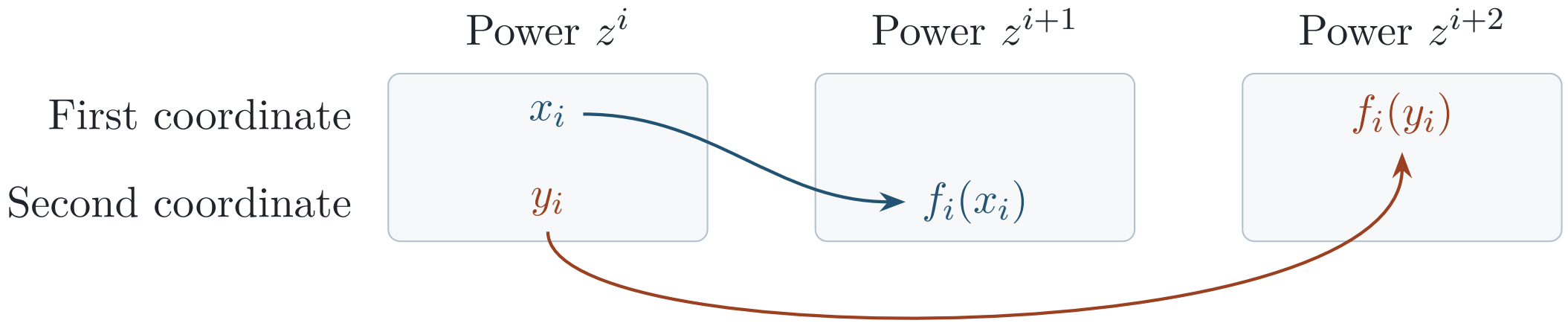

Let $m\ge1$ and $M\ge2$ be integers. Choose a prime $p$ with
$2mM<p<4mM$ by Bertrand's postulate. Put
\[
 z=\frac{1}{1024mM^3},\qquad
 f_i(t)=\frac{t^2+2Mi\,t}{p}
 \quad(0\le i<m,\quad 0\le t<M),
\]
where $i,t$ are integers. Since $t+2Mi<2mM<p$, we have
$0\le f_i(t)<M$. A symbol is an ordered pair of integers from
$\{0,\ldots,M-1\}$. To a word
$A=((x_i,y_i))_{i=0}^{m-1}$ of $m$ symbols we assign the point
\begin{equation}\label{eq:digit-map}
 P(A)=\frac1{4M}\sum_{i=0}^{m-1}z^i
  \big(x_i+z^2 f_i(y_i),\ y_i+z f_i(x_i)\big).
\end{equation}
Both coordinates belong to $[0,1]$, since each is at most
$2M/(4M(1-z))$. Figure~\ref{fig:delays} shows the contribution
of one symbol. In particular we retain the corrections at powers $z^m$
and $z^{m+1}$ after the last symbol.

The reason for the linear term in $f_i$ is worth pointing out.
For two digit values $r,t$ define $S_i(r,t)=r+t+2Mi$. Then
\begin{equation}\label{eq:digit-sum}
 f_i(t)-f_i(r)=(t-r)S_i(r,t)/p.
\end{equation}
For a fixed $i$ the integer $S_i(r,t)$ belongs to
$[2Mi,2Mi+2M-2]$. These intervals are disjoint and lie in $[0,p)$.
Thus a secant of the parabola at one position cannot have the same
slope as a secant at another position. At a single position, secants
from a common point to two different points also have different slopes.
We use both observations below.

\subsection{Comparing two chords}
For distinct words $A,B$, let $i$ be their first differing index. Treating
$z$ as an indeterminate, define the vector polynomial $D$ by
\[
 P(B)-P(A)=\frac{z^i}{4M}D,\qquad D=\sum_{s\ge0}D_s z^s.
\]
For $0\le s<m-i$ let $d_s$ be the symbol of $B$ minus that of $A$ at
position $i+s$. Write $U_s$ and $V_s$ for the differences of the
values of $f_{i+s}$ on their first and second coordinates, respectively,
in the same order. Outside $0\le s<m-i$, set $d_s=(0,0)$ and
$U_s=V_s=0$. Reading off the coefficient of $z^s$ in the normalized
chord gives $D_s=d_s+(V_{s-2},U_{s-1})$ for $s\ge0$. In particular,
\begin{equation}\label{eq:three-coeff}
 D_0=d_0,\qquad D_1=d_1+(0,U_0),\qquad D_2=d_2+(V_0,U_1).
\end{equation}
Each coordinate of each coefficient is bounded in absolute value by
$2M$. In particular the map in~\eqref{eq:digit-map} is injective.
Indeed, $D_0$ is a nonzero integer vector and the sum of all the
remaining terms in either coordinate has absolute value at most
$2Mz/(1-z)<1$ at our chosen value of $z$.

Given any three distinct words, consider the first position at which
their symbols are not all the same. If two agree, call those two
words $A,C$ and the remaining one $B$. Otherwise name them in any
order. Let $i,j$ be the first differing positions for $A,B$ and $A,C$,
respectively. Then $i\le j$. If $i=j$, all three symbols there are
distinct. Define $E=\sum_{s\ge0}E_s z^s$ for $A,C$ as above, so that
$P(C)-P(A)=z^j E/(4M)$. Write $u=D_0$ and $v=E_0$, and use the
subscripts $x,y$ for their coordinates. For two vectors let $\det$
denote the determinant with these vectors as columns.

\begin{figure}[htbp]
\centering
\begin{tikzpicture}[x=1cm,y=1cm,font=\small,line cap=round,line join=round]
 \foreach \shift in {0,7.5}{
  \begin{scope}[xshift=\shift cm]
   \draw[sfink!45,thin,dashed] (-2.47,2.25)--(2.47,2.25);
   \draw[sfink,thick] (0,2.25)--(0,2.66) node[above] {$A,B,C$};
  \end{scope}
 }
 \node[sfink,anchor=east] at (-2.48,2.25) {$i{=}j$};
 \draw[sfrust,very thick] (0,2.25)--(-1.95,.28);
 \draw[sfblue,very thick] (0,2.25)--(0,.28);
 \draw[sfblue,very thick] (0,2.25)--(1.95,.28);
 \fill[sfink] (0,2.25) circle (2.1pt);
 \foreach \x/\word/\col in {-1.95/B/sfrust,0/A/sfblue,1.95/C/sfblue}{
  \fill[\col] (\x,.28) circle (1.9pt) node[below=1.5pt] {$\word$};
 }
 \begin{scope}[xshift=7.5cm]
  \node[anchor=east] at (-2.48,2.25) {$i$};
  \draw[sfink!45,thin,dashed] (-2.47,1.18)--(2.47,1.18);
  \node[anchor=east] at (-2.48,1.18) {$j$};
  \draw[sfrust,very thick] (0,2.25)--(-1.95,.28);
  \draw[sfblue,very thick] (0,2.25)--(.98,1.18);
  \node[sfblue,anchor=west] at (.84,1.8) {$A,C$};
  \draw[sfblue,very thick] (0,.28)--(.98,1.18)--(1.95,.28);
  \foreach \x/\word/\col in {-1.95/B/sfrust,0/A/sfblue,1.95/C/sfblue}{
   \fill[\col] (\x,.28) circle (1.9pt) node[below=1.5pt] {$\word$};
  }
  \fill[sfink] (0,2.25) circle (2.1pt) (.98,1.18) circle (2.1pt);
 \end{scope}
\end{tikzpicture}
\caption{Read the words from top to bottom. On the left all three
symbols differ at position $i$. On the right $B$ separates at $i$,
while $A$ and $C$ agree through position $j-1$. Thus the chord from
$P(A)$ to $P(B)$ has a factor $z^i$, and the one from $P(A)$ to
$P(C)$ has a factor $z^j$.}\label{fig:split}
\end{figure}
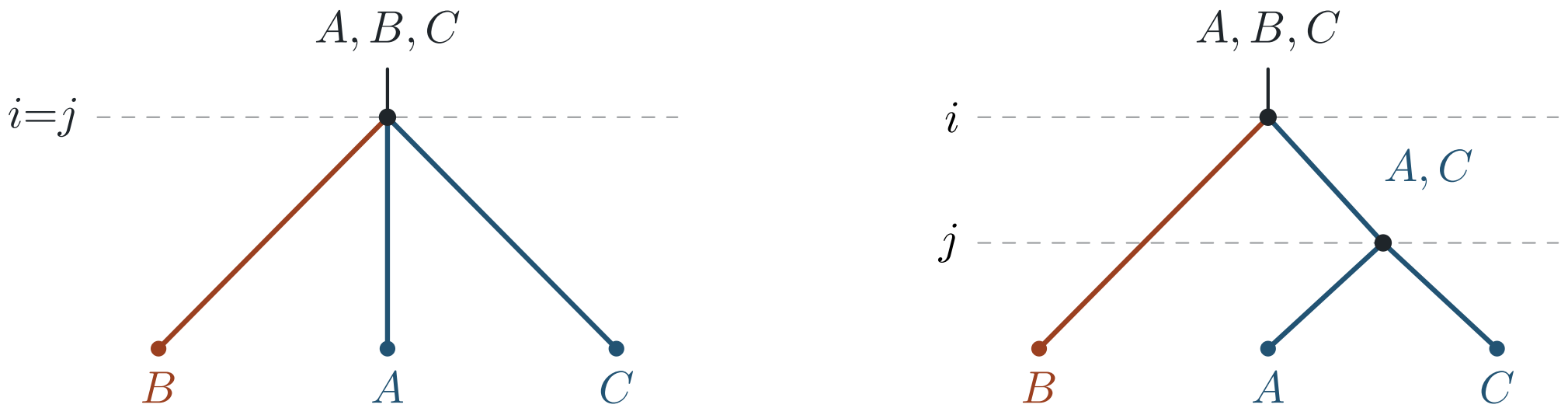

Figure~\ref{fig:split} illustrates the cases $i=j$ and $i<j$.

\begin{lemma}\label{lem:first-coefficient}
Write $\det(D,E)=\sum_{s\ge0} c_s z^s$. The first nonzero coefficient
has index $k\le2$ and satisfies $|c_k|\ge1/p$.
\end{lemma}
\begin{proof}
If $c_0=\det(u,v)\ne0$, its absolute value is at least one. We may
therefore assume that $u$ and $v$ are parallel.

For $a\in\{x,y\}$ let $S^a_{AB}$ be the value of $S_i$ on the
$a$-coordinates of the symbols of $A,B$ at $i$. Define $S^a_{AC}$
using $j$ in place of $i$. Whenever $u_a v_a\ne0$ we have
$S^a_{AB}\ne S^a_{AC}$. For $i<j$ this follows from the disjoint
intervals following~\eqref{eq:digit-sum}. For $i=j$ the three symbols are
distinct points on a line whose direction has nonzero $a$-coordinate.
Their $a$-coordinates are therefore distinct.

Suppose first that $u_x\ne0$. Then $v_x\ne0$. By
\eqref{eq:digit-sum} and~\eqref{eq:three-coeff},
\[
 c_1=\det(D_1,v)+\det(u,E_1)
 \in\mathbb Z+\frac{u_xv_x}{p}(S^x_{AC}-S^x_{AB}).
\]
All three factors of the numerator are nonzero integers of absolute
value less than $p$. As $p$ is prime, $pc_1$ is an integer not divisible
by $p$. In particular $|c_1|\ge1/p$.

It remains to consider $u_x=v_x=0$. Then $u_yv_y\ne0$. At the first
differing position of each pair the two $x$-coordinates agree, so the
correction in degree one vanishes in both normalized chords. Hence
$D_1$ and $E_1$ are integer vectors.
Thus $c_1$ is an integer. If it is nonzero we are done. Otherwise,
\begin{align*}
 c_2&=\det(D_2,v)+\det(D_1,E_1)+\det(u,E_2)\\
    &\in\mathbb Z+\frac{u_yv_y}{p}(S^y_{AB}-S^y_{AC}).
\end{align*}
The middle determinant is integral. In the other two determinants,
the second coordinates of $D_2$ and $E_2$ do not occur, since $u$ and
$v$ are vertical. In particular there is no contribution from $U_1$
or its analogue for $E$. As before, $pc_2$ is an integer not divisible
by $p$, so $|c_2|\ge1/p$.
\end{proof}

\subsection{From the determinant to the width}
For an integer $1\le h\le m$, the first $h$ symbols of a word are
those in positions $0,\ldots,h-1$.

\begin{lemma}\label{lem:finite-width}
If three words have pairwise distinct prefixes of length $h$, then
their points in~\eqref{eq:digit-map} have minimum strip width at
least $z^{h+2}$. In particular,
\[
 \Phi(M^{2m})\ge (1024mM^3)^{-(m+2)}.
\]
\end{lemma}
\begin{proof}
We return to the chosen value of $z$. By bilinearity,
\[
 c_s=\sum_{a=0}^s\det(D_a,E_{s-a}),\qquad |c_s|\le 8(s+1)M^2,
\]
since all coordinates of the coefficients are at most $2M$ in absolute
value. Let $k\le2$ be the index in Lemma~\ref{lem:first-coefficient}.
After factoring out $z^k$, we bound the terms following $c_k$ by
\begin{align*}
 \sum_{r\ge1}|c_{k+r}|z^r
 &\le 8M^2\sum_{r\ge1}(r+3)z^r\\
 &=8M^2z\left(\frac1{(1-z)^2}+\frac3{1-z}\right)
 \le 80M^2z<\frac1{2p}.
\end{align*}
Here $z\le1/2$ and $80M^2z=5/(64mM)<1/(8mM)<1/(2p)$.
Thus $|\det(D,E)|\ge z^k/(2p)\ge z^2/(2p)$. Later coefficients may
have denominator $p^2$. We need the divisibility argument only for
the first nonzero coefficient.

The two original chords have factors $z^i/(4M)$ and $z^j/(4M)$.
Hence twice the area is at least $z^{i+j+2}/(32pM^2)$. All three words
agree before $i$, so the difference in each coordinate of any pair is
at most $2Mz^i/(4M(1-z))\le z^i$. The longest side has length at most
$2z^i$. Dividing by this upper bound cancels the factor $z^i$ from the
area estimate. By Section~\ref{subsec:heilbronn} the width is at least
\[
 \frac{z^{j+2}}{64pM^2}\ge \frac{z^{h+1}}{64pM^2}\ge z^{h+2}.
\]
Indeed, the prefixes distinguish all three words, so $j\le h-1$, and
$64pM^2z<1/4$. For $h=m$ we obtain $M^{2m}$ distinct points with the
stated minimum width.
\end{proof}

For any $n\ge3$ and $m\ge1$, take $M=\lceil n^{1/(2m)}\rceil\le2n^{1/(2m)}$.
There are at least $n$ points, and deleting points cannot decrease
the minimum strip width. Consequently
\begin{equation}\label{eq:finite-all}
 \Phi(n)\ge (8192m)^{-(m+2)}n^{-3/2-3/m}.
\end{equation}
For example, $m=30$ gives the exponent $8/5$. Letting $m$ increase
gives the bound in Theorem~\ref{thm:main} for each $n$ separately.
Indeed, for large $n$ take $m=\lceil\sqrt{\log n/\log\log n}\rceil$.
Then both $(m+2)\log(8192m)$ and $3\log n/m$ are of order
$\sqrt{\log n\,\log\log n}$. The exponent $3/2$ comes from the
fact that each position gives $M^2$
choices at a cost of a factor $1024mM^3$ in the scale.

\section{One sequence for all prefix lengths}\label{sec:sequence}

A different finite set for each $n$ does not give the sequence in
Theorem~\ref{thm:main}. We shall group the symbols into successive
blocks and place a small copy of one finite set at each point of the
preceding set. The zero word represents the origin, so each old point
can be retained by appending zero words.

Given three distinct lists of words, consider the first block in which
the three words are not all equal.
If the three words there are distinct, we apply the finite width bound
and control the later displacements. If two words agree, the third
point lies in a different copy. We arrange that the chord inside a copy
has smaller slope than either chord joining it to the third point.

\subsection{The directions of the chords of one block}
\begin{figure}[htbp]
\centering
\begin{tikzpicture}[x=4.8cm,y=1.07cm,>=Stealth,font=\small,line cap=round]
 \foreach \b in {0,1,2}{
  \draw[sfink!19,thin] (-.06,\b)--(2.07,\b);
  \node[anchor=east,sfink] at (-.08,\b) {$y=\b$};
 }
 \draw[sfink!65,->] (-.10,-.66)--(2.53,-.66) node[right] {$u$};
 \foreach \a/\col in {0/sfblue,1/sfrust,2/sfblue}{
  \draw[\col,thick] (\a,0)--(\a,2) node[above=3pt] {$x=\a$};
  \draw[\col!18,line width=5.0pt] (\a,-.66)--({\a+1/3},-.66);
  \foreach \b in {0,1,2}{
   \draw[\col!80,densely dashed] (\a,\b)--({\a+\b/6},0)--({\a+\b/6},-.66);
   \fill[\col] ({\a+\b/6},-.66) circle (1.7pt);
   \fill[\col] (\a,\b) circle (2.1pt);
  }
 }
 \foreach \t/\lab in {0/0,1/{\frac16},2/{\frac13},6/1,7/{\frac76},8/{\frac43},12/2,13/{\frac{13}6},14/{\frac73}}{
  \node[below=2pt] at ({\t/6},-.66) {$\lab$};
 }
 \draw[<->,sfink] (.333333,-.36)--node[above=-1pt,fill=white,inner sep=1.3pt] {$2/3$} (1,-.36);
\end{tikzpicture}
\caption{The first coordinate $u=x+y/6$ for $M=3$. Follow the dashed
lines from the grid to the $u$-axis. Consecutive points in one column
are separated by $1/6$, and the gap between consecutive columns is
$2/3$.}\label{fig:shear}
\end{figure}
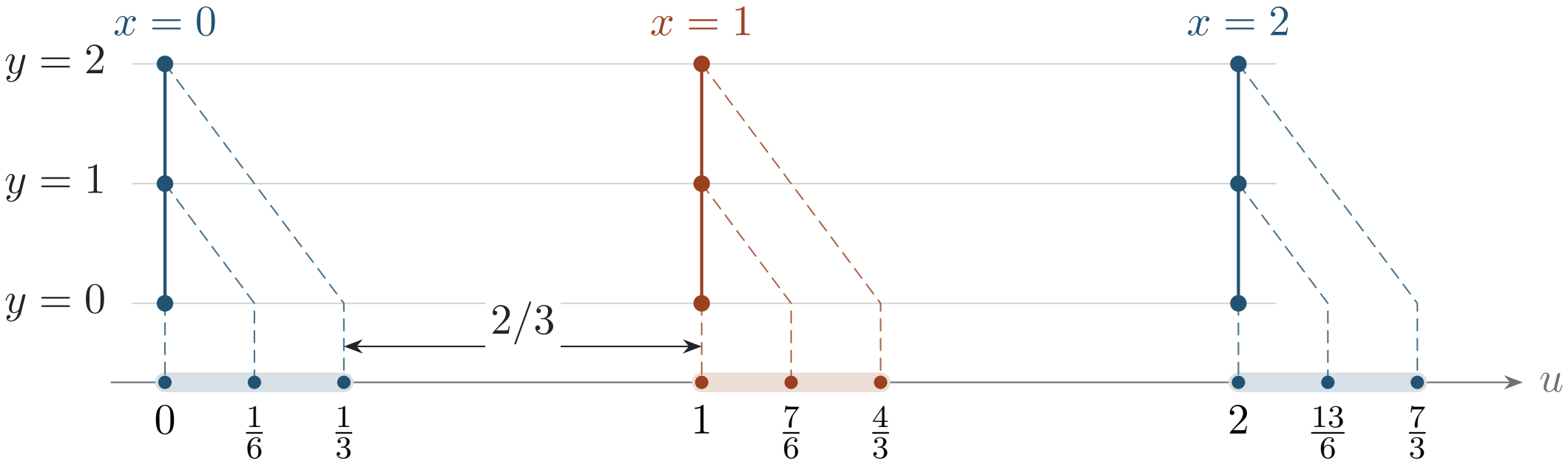

For the moment fix $m,M$ and $z$ as in Section~\ref{sec:construction}.
For $(x,y)\in\mathbb R^2$ put
\[
 u=x+\frac{y}{2M},\qquad
 T_M(x,y)=\left(u,\frac{u}{M}+\frac{y}{128M^2}\right).
\]
Consider the difference $(a,b)$ of two distinct symbols, so that
$|a|,|b|<M$. The change in $u$ is $(2Ma+b)/(2M)$. If $a\ne0$, then
$|2Ma+b|\ge 2M-|b|>M$. If $a=0$, then $b\ne0$. Thus even a vertical
step gives a nonzero horizontal displacement (Figure~\ref{fig:shear}).

\begin{lemma}\label{lem:one-block}
Every chord joining two different points $T_M(P(A))$ and $T_M(P(B))$
has slope within $1/(32M)$ of $1/M$. If the words have different
prefixes of length $h$, where $1\le h\le m$, their horizontal distance
is at least $z^h$. Three words with pairwise distinct prefixes of length
$h$ give a triangle of width at least $2z^{h+3}$ after applying $T_M$.
\end{lemma}
\begin{proof}
Let $i$ be the first position where $A$ and $B$ differ and let $(a,b)$
be the symbol of $B$ minus that of $A$ at $i$. By~\eqref{eq:three-coeff}
and the coefficient bound following it,
\[
 (\Delta x,\Delta y)=P(B)-P(A)=\frac{z^i}{4M}(a+\xi,b+\eta),
 \qquad |\xi|,|\eta|\le\frac{2Mz}{1-z}\le4Mz.
\]
Put $\ell=2Ma+b$. The observation above gives
$|\ell|\ge\max\{1,|b|\}$. Write
\[
 \Delta u=\Delta x+\frac{\Delta y}{2M}=\frac{z^i}{4M}q,
 \qquad q=\frac{\ell}{2M}+\xi+\frac{\eta}{2M}.
\]
Since $6Mz\le1/(6M)$, we have
\[
 |q|\ge\frac{|\ell|}{2M}-6Mz\ge\frac{|\ell|}{3M},
 \qquad |b+\eta|\le |\ell|+4Mz\le\tfrac43|\ell|.
\]
Hence $|\Delta y/\Delta u|=|b+\eta|/|q|\le4M$. The transformed slope is
$1/M+(\Delta y/\Delta u)/(128M^2)$, proving the first assertion. If
$i\le h-1$, then $|\Delta u|\ge z^{h-1}/(12M^2)\ge z^h$.

The determinant of $T_M$ is $1/(128M^2)$. Its operator norm for
Euclidean length is at most two, since the sum of the squares of
its four matrix entries is less than four for $M\ge2$. Dividing twice
the transformed area by the new longest side and using
Lemma~\ref{lem:finite-width} gives width at least
\[
 \frac{z^{h+2}}{256M^2}\ge 2z^{h+3}.
\]
Both comparisons of powers of $z$ follow from $512M^2z\le1$.
\end{proof}

\subsection{Combining the blocks}
For each integer $r\ge1$ put
\begin{equation}\label{eq:block-parameters}
 m_r=2^r,\qquad M_r=2^{r2^r},\qquad z_r=(1024m_rM_r^3)^{-1}.
\end{equation}
For each $r$ fix a prime between $2m_rM_r$ and $4m_rM_r$ once and for
all. Let $P_r$ be the map in~\eqref{eq:digit-map} for these parameters.
Its argument $A_r$ is a word of length $m_r$ on the $M_r$ by $M_r$ grid.
Put
\[
 R_0=1/4,\qquad R_r=R_{r-1}z_r^{m_r+10}.
\]
The extra ten powers of $z_r$ leave enough room for all subsequent
blocks. To each infinite list $\mathbf A=(A_1,A_2,\ldots)$ assign
\begin{equation}\label{eq:full-map}
 F(\mathbf A)=\sum_{r\ge1} R_{r-1}T_{M_r}(P_r(A_r)).
\end{equation}
Let $X$ be the set of first coordinates of $F(\mathbf A)$ as $\mathbf A$
ranges over \emph{all} infinite lists.
Write $\|\cdot\|$ for Euclidean length. The two coordinates of $T_M(x,y)$
on the unit square lie in $[0,5/4]$ and $[0,1]$, respectively. Thus
$\|T_M(x,y)\|\le2$. Since $R_r\le R_{r-1}/2$, the series converges
uniformly and the tail after block $r$ has length at most
$2\sum_{t\ge r}R_t\le4R_r$. Taking $r=0$ and using nonnegativity of both
coordinates shows that every point lies in the unit square.

The prefix at level $(r,h)$ consists of the blocks before $r$ and the
first $h$ symbols of block $r$, where $0\le h\le m_r$. Thus $(r,0)$
and $(r-1,m_{r-1})$ describe the same prefix when $r>1$. We count
each nonempty level only once, using $1\le h\le m_r$, and put
\[
 \rho_{r,h}=R_{r-1}z_r^h,\qquad W_{r,h}=\rho_{r,h}z_r^3.
\]
The first quantity measures horizontal separation and the second gives
our width bound. Within a block both are multiplied by $z_r$ at each
step. Both also decrease at a block boundary, since
$W_{r+1,1}<\rho_{r+1,1}<R_r<W_{r,m_r}<\rho_{r,m_r}$.

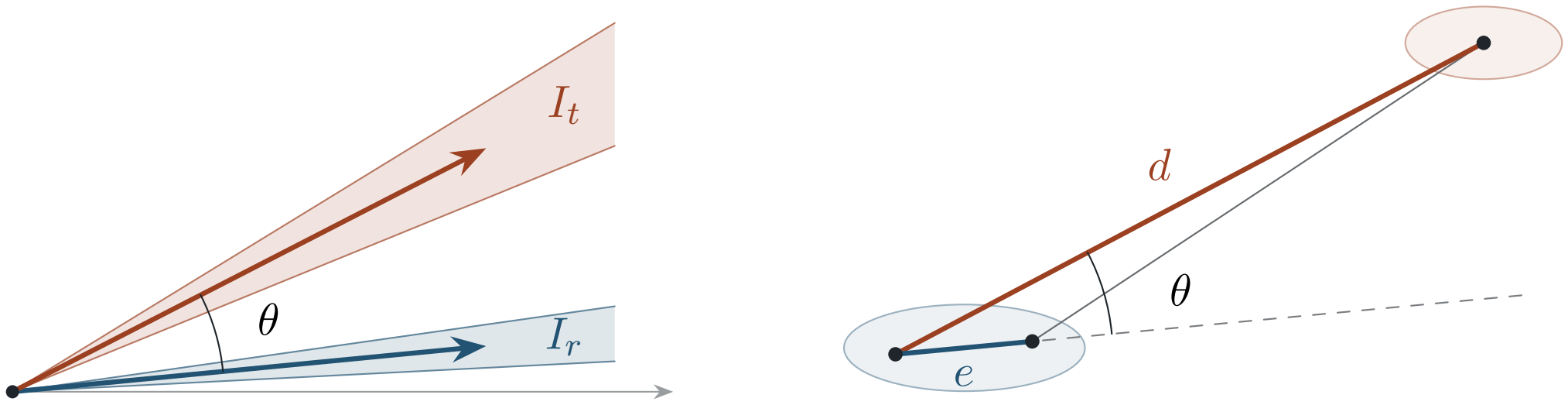
\begin{figure}[htbp]
\centering
\begin{tikzpicture}[x=1cm,y=1cm,>=Stealth,font=\small,line cap=round]
 \begin{scope}
  \draw[sfink!45,->] (0,0)--(5.65,0);
  \fill[sfblue!14] (0,0)--(5.15,.26)--(5.15,.73)--cycle;
  \fill[sfrust!14] (0,0)--(5.15,2.1)--(5.15,3.15)--cycle;
  \foreach \y in {.26,.73} {\draw[sfblue!70] (0,0)--(5.15,\y);}
  \foreach \y in {2.1,3.15} {\draw[sfrust!70] (0,0)--(5.15,\y);}
  \draw[sfblue,very thick,->] (0,0)--(4.05,.39);
  \draw[sfrust,very thick,->] (0,0)--(4.05,2.08);
  \draw[sfink] (1.80,.173) arc[start angle=5.5,end angle=27.2,radius=1.81];
  \node at (2.19,.62) {$\theta$};
  \node[sfblue] at (4.72,.47) {$I_r$};
  \node[sfrust] at (4.72,2.45) {$I_t$};
  \fill[sfink] (0,0) circle (1.6pt);
  \node at (2.65,-.62) {(a) Slopes for $t<r$};
 \end{scope}
 \begin{scope}[xshift=7.3cm]
  \coordinate (A) at (.25,.32); \coordinate (B) at (1.42,.43);
  \coordinate (C) at (5.28,2.98);
  \fill[sfblue!8,draw=sfblue!45] (.84,.375) ellipse (1.03 and .37);
  \fill[sfrust!8,draw=sfrust!45] (5.28,2.98) ellipse (.67 and .31);
  \draw[sfink!60,dashed] (A)--(5.65,.828);
  \draw[sfink!68] (B)--(C);
  \draw[sfrust,very thick] (A)--node[above left] {$d$} (C);
  \draw[sfblue,very thick] (A)--node[below] {$e$} (B);
  \draw[sfink] (2.10,.494) arc[start angle=5.37,end angle=27.87,radius=1.86];
  \node at (2.69,.87) {$\theta$};
  \foreach \v in {A,B,C} {\fill[sfink] (\v) circle (1.75pt);}
  \node at (2.76,-.62) {(b) Two points in one copy};
 \end{scope}
\end{tikzpicture}
\caption{The two sides have different directions because their endpoints
first separate in different blocks. The side labelled $e$ belongs to
the later block $r$. Extending it makes the angle at the common vertex
visible. The ranges of slopes and the smaller copy are enlarged for
clarity.}\label{fig:two-blocks}
\end{figure}

\begin{lemma}\label{lem:all-prefixes}
For $1\le h\le m_r$, the images of two lists with different prefixes
at level $(r,h)$ are separated horizontally by at least $\rho_{r,h}/2$.
The images of three lists with pairwise distinct prefixes at this level
have minimum strip width at least $W_{r,h}$.
\end{lemma}
\begin{proof}
We may always stop at the first level at which the relevant prefixes
are pairwise distinct, since the bounds decrease thereafter. At such
a level $(r,h)$ abbreviate $\rho=\rho_{r,h}$ and $W=W_{r,h}$. Each
endpoint moves by at most $4R_r$ when we restore the blocks after $r$.
Thus the chord changes by a vector of length at most
\begin{equation}\label{eq:tail-room}
 8R_r=8z_r^{m_r+7-h}W\le W.
\end{equation}

\smallskip\noindent
\emph{Two lists.} Their first difference is in block $r$. After we
truncate both sums at this block, the horizontal component $u$ of
the chord satisfies $|u|\ge\rho$ by Lemma~\ref{lem:one-block}. Write
the truncated chord as $(u,su)$ and the contribution of the tails as
$(a,b)$. By~\eqref{eq:tail-room}, $|a|,|b|\le W$, so $|u+a|\ge\rho-W\ge\rho/2$.
This proves horizontal separation, and in particular different lists
always give different points. We also need the direction of this chord.
Since $|s|\le1$, the change in slope satisfies
\[
 \left|\frac{su+b}{u+a}-s\right|=\frac{|b-sa|}{|u+a|}
 \le\frac{4W}{\rho}=4z_r^3\le\frac1{16M_r}.
\]
Adding the error $1/(32M_r)$ from Lemma~\ref{lem:one-block} gives a
total deviation of at most $3/(32M_r)<1/(8M_r)$ from $1/M_r$. Thus every
chord whose endpoints first differ in block $r$ has slope in
\begin{equation}\label{eq:direction-range}
 I_r=\left[\frac7{8M_r},\frac9{8M_r}\right].
\end{equation}

\smallskip\noindent
\emph{Three lists.} Take $(r,h)$ to be the first level distinguishing
all three. Before block $r$ there are either one or two distinct
prefixes. Three distinct prefixes would contradict the choice of $r$.

If all three agree before block $r$, their first $h$ symbols in this
block are pairwise distinct as words. The truncated triangle is a
translate of a triangle from Lemma~\ref{lem:one-block} scaled by
$R_{r-1}$. Its width is at least $2R_{r-1}z_r^{h+3}=2W$. In any
projection each point moves by at most $4R_r$, so the maximum and
minimum each change by at most $4R_r$, even if the extreme points
change. By~\eqref{eq:tail-room} every projected span remains at least
$2W-8R_r\ge W$.

Suppose next that two lists agree before block $r$ and the third
first differs from them in block $t<r$. Let $e$ be the length of the
side joining the two points which separate in block $r$, and $d$ the
length of either other side (Figure~\ref{fig:two-blocks}). Apply the
two-list estimate at $(r,h)$ and $(t,m_t)$, respectively. Since
$R_t=\rho_{t,m_t}z_t^{10}$, we obtain
\[
 e\ge\rho/2,\qquad d\ge\rho_{t,m_t}/2\ge R_t\ge R_{r-1}\ge\rho.
\]
The two slopes $s_r\in I_r$ and $s_t\in I_t$ are at most one. Since
$M_r\ge2M_t$, we have $s_t-s_r\ge(7/8-9/16)/M_t=5/(16M_t)$.
For the angle $\theta$ between these sides we obtain
\[
 |\sin\theta|=\frac{|s_t-s_r|}{\sqrt{1+s_t^2}\sqrt{1+s_r^2}}
 \ge\frac1{8M_t}.
\]
The longest side is at most $d+e$, so the width is at least
\[
 \frac{de|\sin\theta|}{d+e}\ge\frac{\min(d,e)}{16M_t}
 \ge\frac{\rho}{32M_t}\ge \rho z_r^3=W.
\]
The last inequality follows from $z_r^3\le1/(64M_r)$ and $t<r$.
\end{proof}

\subsection{Ordering the points}
Let $N_0=1$ and let $N_r$ be the number of choices through block $r$.
For $0\le h\le m_r$, denote by $K_{r,h}$ the number of prefixes at
level $(r,h)$. Thus
\[
 N_r=\prod_{t=1}^r M_t^{2m_t},\qquad K_{r,h}=N_{r-1}M_r^{2h}.
\]
In particular $K_{r,0}=N_{r-1}$ and $K_{r,m_r}=N_r$. For $1\le h\le m_r$
we claim that
\begin{equation}\label{eq:cost-of-block}
 \log(1/W_{r,h})=\tfrac32\log K_{r,h}+O(r2^r).
\end{equation}
To see this, put $L_t=\log(1024m_t)$, so that $\log(1/z_t)=3\log M_t+L_t$.
On subtracting $\tfrac32\log K_{r,h}$ from $\log(1/W_{r,h})$, we are
left with
\[
 \log 4+\sum_{t<r}\big(30\log M_t+(m_t+10)L_t\big)
       +9\log M_r+(h+3)L_r.
\]
Each completed block contributes $O(t2^t)$, and the last two terms are
$O(r2^r)$ uniformly for $1\le h\le m_r$. Since
$\sum_{t<r}t2^t\le r2^r$, this proves~\eqref{eq:cost-of-block}.
On the other hand,
\begin{equation}\label{eq:count-growth}
 \log N_r=2\log 2\sum_{t=1}^r t4^t.
\end{equation}
Thus the error in~\eqref{eq:cost-of-block} is small compared with
$\log N_{r-1}$, even at the first symbol of a new block as $r\to\infty$.

\repeattheorem{thm:main}{\sequenceStatement}
\begin{proof}
We order the lists which are eventually zero so that, at every level
$(r,h)$, the first $K_{r,h}$ lists contain each prefix of that level
exactly once. The important point is that the order is fixed before
we choose $n$.

Number the symbols $(x,y)$ of block $r$ by $x+M_r y$, from $0$ to
$M_r^2-1$. To form $p_j$, start with $j-1$ and read the positions in
order. At each position in block $r$, divide the current integer by
$M_r^2$. Record the remainder as the symbol number and continue with
the quotient. Every divisor is at least $16$, so the quotient eventually
vanishes. Fill all remaining positions with $(0,0)$ and apply
\eqref{eq:full-map} to this list.

To check the ordering, let $b_1,\ldots,b_q$ be the successive divisors
through a given level $(r,h)$, and let $d_1,\ldots,d_q$ be the
remainders. Write $Q$ for the quotient after these $q$ divisions. The
product $b_1\cdots b_q$ equals $K_{r,h}$. Substitution gives
\[
 j-1=\sum_{i=1}^q d_i\prod_{a<i} b_a+K_{r,h}Q,
\]
where an empty product is one. Equal prefixes therefore imply equal
residues of $j-1$ modulo $K_{r,h}$. For $1\le j\le K_{r,h}$ these
residues are distinct, so the first $K_{r,h}$ lists exhaust the
$K_{r,h}$ prefixes. For these indices $Q=0$, so the lists also exhaust
all continuations of these prefixes by zeros. Since the divisions do
not depend on the stopping level, this holds at every level for the
same sequence. Any two indices eventually lie in such an initial
segment, and Lemma~\ref{lem:all-prefixes} separates their points.

For instance, the first block has $m_1=2$ and $M_1=4$. Thus both
divisors are $16$. Figure~\ref{fig:order} shows why we record the
first remainder as the first symbol.

\begin{figure}[htbp]
\centering
\begin{tikzpicture}[x=.79cm,y=.57cm,font=\footnotesize,line cap=round]
 \node[sfink] at (7.5,2.1) {First symbol number $d_1$};
 \node[sfink] at (-1.53,1.00) {$d_2$};
 \fill[sfblue!14] (-.5,.5) rectangle (15.5,-1.5);
 \fill[sfblue!14] (-.5,-1.5) rectangle (4.5,-2.5);
 \fill[sfrust!19] (3.5,-1.5) rectangle (4.5,-2.5);
 \foreach \c in {0,...,15}{
   \node[sfblue] at (\c,1) {$\c$};
   \draw[thin,sfink!15] (\c-.5,.5)--(\c-.5,-2.5);
   \draw[thin,sfink!15] (\c-.5,-3.5)--(\c-.5,-4.5);
   \foreach \r/\v in {0/0,1/1,2/2,15/4}{
    \pgfmathtruncatemacro{\idx}{1+\c+16*\r}
    \node[sfink] at (\c,-\v) {$\idx$};
   }
 }
 \foreach \r/\v in {0/0,1/1,2/2,15/4}{\node[sfblue] at (-1.53,-\v) {$\r$};}
 \foreach \v in {-.5,-1.5,-2.5,-3.5}{\draw[sfink!20,thin] (-.5,\v)--(15.5,\v);}
 \foreach \c in {0,5,10,15}{\node[sfink!65] at (\c,-2.90) {$\vdots$};}
 \draw[sfink!65] (-.5,.5)--(15.5,.5) (-.5,-4.5)--(15.5,-4.5);
 \draw[sfink!30] (15.5,.5)--(15.5,-2.5) (15.5,-3.5)--(15.5,-4.5);
 \draw[sfblue,thick] (-.5,.5)--(15.5,.5)--(15.5,-1.5)--(4.5,-1.5)--(4.5,-2.5)--(-.5,-2.5)--cycle;
 \draw[sfrust,very thick] (3.5,-1.5) rectangle (4.5,-2.5);
\end{tikzpicture}
\caption{The entry in column $d_1$ and row $d_2$ is the index
$j=1+d_1+16d_2$. The first $16$ points use each first symbol once.
The shaded cells give the first $37$ points. Some first symbols have
already occurred three times, but the pairs are all distinct. For
example, $37-1=4+16\cdot2$, so $p_{37}$ has symbol numbers $(4,2)$.}
\label{fig:order}
\end{figure}

Given $n\ge3$, take the first level $(r,h)$ with $K_{r,h}\ge n$. Thus
$K_{r,h-1}<n\le K_{r,h}$. By Lemma~\ref{lem:all-prefixes}, every
triple among the first $n$ points has width at least $W_{r,h}$.
Since $K_{r,h}<nM_r^2$ and $\log M_r=O(r2^r)$, estimate~\eqref{eq:cost-of-block} gives
\[
 \log(1/W_{r,h})\le\tfrac32\log n+O(r2^r).
\]
For $r\ge2$, even if $h=1$, we have $N_{r-1}<n\le N_r$. By
\eqref{eq:count-growth},
\[
 (r-1)4^{r-1}<\frac{\log n}{2\log 2}
 \le\sum_{t=1}^r t4^t\le\tfrac43 r4^r.
\]
Thus $\log n$ is of order $r4^r$ and $\log\log n$ is of order $r$.
It follows that $r2^r=O(\sqrt{\log n\,\log\log n})$. Since
$\log\log 3>0$, increasing the implied constant covers the finitely
many $n\ge3$ in the first block.
This proves the first assertion. The second follows from
$\sqrt{\log n\,\log\log n}=o(\log n)$.
\end{proof}

\subsection{A remark on the exponent}\label{subsec:horizontal}
Could we improve the exponent by choosing different heights for the
same horizontal coordinates? For all sufficiently large $n$, every
$n$-point set $P\subset X\times[0,1]$ satisfies
\begin{equation}\label{eq:restricted}
 \Phi(P)\le n^{-3/2}\exp\!\left(-\Omega\!\left(\sqrt{\log n\,\log\log n}\right)\right).
\end{equation}
Thus, for this particular $X$, even the factor following $n^{-3/2}$ in
Theorem~\ref{thm:main} is necessary up to the constant in the exponent.

Choose consecutive levels with $2K_{r,h}<n\le2K_{r,h+1}$, where
$0\le h<m_r$. At a block boundary we use $h=0$. Fix a prefix at $(r,h)$, including all
corrections due to its symbols, even those at later powers of $z_r$.
In each coordinate the unread symbols in this block contribute at most
$z_r^h/(2(1-z_r))\le z_r^h$ before the transformation and scaling.
All contributions are nonnegative. Hence the first coordinates with
this prefix lie in an interval of length at most
$(5/4)R_{r-1}z_r^h+4R_r\le 8R_{r-1}z_r^h$. There are $K_{r,h}$ such
intervals, so one contains the first coordinates of three points. Thus
\[
 n^{3/2}\Phi(P)\le 8(2K_{r,h+1})^{3/2}R_{r-1}z_r^h
 \le 8\cdot2^{3/2}R_{r-1}N_{r-1}^{3/2}M_r^3,
\]
since $M_r^3z_r<1$. For $r\ge2$ we have $M_r\le M_{r-1}^4$ and
\[
 R_{r-1}N_{r-1}^{3/2}=\tfrac14\prod_{t<r}(z_tM_t^3)^{m_t}z_t^{10}
 \le\tfrac14 M_{r-1}^{-30}.
\]
Thus $n^{3/2}\Phi(P)\le 2^{5/2}M_{r-1}^{-18}$. Now $n\le2N_r$ and
\eqref{eq:count-growth} give $\sqrt{\log n\,\log\log n}=O(r2^r)
=O(\log M_{r-1})$. This proves~\eqref{eq:restricted}.

For completeness, we show that $X$ has Hausdorff dimension $2/3$.
Here it is important to use all infinite lists, since the eventually
zero lists give only a countable set. Fixing $r$ complete blocks gives
$N_r$ intervals of length at most $4R_r\le N_r^{-3/2}$. For $s>2/3$
the sum of the $s$th powers of their lengths is at most
$N_r^{1-3s/2}\to0$, proving the upper bound.

For the reverse inequality choose every symbol independently and
uniformly. Let $\mu$ be the distribution of the first coordinate in
\eqref{eq:full-map}. The map is continuous on the product of the finite
symbol sets by uniform convergence. Hence the images of lists with
a fixed prefix are compact. At level $(r,h)$ these sets are disjoint
by Lemma~\ref{lem:all-prefixes} and each has mass $1/K_{r,h}$.

Let $W'$ be the width bound at the next level, using $(r+1,1)$ after
$(r,m_r)$. One more symbol increases the logarithm of the prefix count
by at most $2\log M_{r+1}=O(r2^r)$. Thus~\eqref{eq:cost-of-block} gives
\[
 \log(1/W')=\tfrac32\log K_{r,h}+O(r2^r)
          =(\tfrac32+o(1))\log K_{r,h},
\]
uniformly in $h$, since $\log K_{r,h}\ge\log N_{r-1}$ and
$r2^r=o(\log N_{r-1})$ by~\eqref{eq:count-growth}. Fix $0<s<2/3$. For a sufficiently short interval $J$ of positive
length, choose the level with $W'\le |J|<W_{r,h}$. Since
$W_{r,h}\le\rho_{r,h}/2$, the interval meets at most one prefix class.
The preceding display gives $s\log(1/W')\le\log K_{r,h}$ and hence
\[
 \mu(J)\le 1/K_{r,h}\le (W')^s\le |J|^s.
\]
Summing over any cover by sufficiently short intervals gives a sum of
$s$th powers at least $\mu(X)=1$. This proves the lower bound.

\section{Rounding to the integer grid}\label{sec:grid}

For an integer $N\ge1$, let $M(N)$ be the largest size of a subset of
$\{0,\ldots,N\}^2$ with at most two points in every strip of width one.
Carbery \cite[Theorem~2 and pp.~531--533]{Carbery} considered the
corresponding maximum $A_2(L,2)$ on $\{1,\ldots,L\}^2$ for tubes of
radius one. He obtained a lower bound of order $L^{1/2}$ and noted the
logarithmic gain from the area construction of Koml\'os, Pintz and
Szemer\'edi. He asked whether $A_2(L,2)=o(L)$. Since his tubes have
width two, translation and dilation by two give
\[
 A_2(N+1,2)\le M(N)\le A_2(2N+1,2).
\]
Thus his question is equivalent to asking whether $M(N)=o(N)$.

For integers $n\ge3$ and $N\ge1$ we have
\begin{equation}\label{eq:grid-comparison}
 \Phi(n)>\frac{1+\sqrt2}{N}
 \quad\Longrightarrow\quad M(N)\ge n
 \quad\Longrightarrow\quad \Phi(n)>\frac1N .
\end{equation}
For the first implication, the strict inequality and the definition of
the supremum give a set $P$ with $|P|=n$ and $\Phi(P)>(1+\sqrt2)/N$.
Dilate $P$ by $N$ and round each coordinate to a nearest integer. Each
point moves by at most $\sqrt2/2$. If the images of three distinct
points lie in a strip of width one, widening it by $\sqrt2/2$ on each
side covers those three points before rounding. This contradicts
$N\Phi(P)>1+\sqrt2$. The same argument rules out coincident images,
since two coincident images and any third lie on a line.

For the second implication take $n$ points of an admissible grid set.
Their minimum strip width is attained and so exceeds one. Dividing
the coordinates by $N$ proves the claim.

In particular, Carbery's question is equivalent to
Conjecture~\ref{conj:strip}. If $m=M(N)\ge\eta N$ for some $\eta>0$
and arbitrarily large $N$, then $m\Phi(m)>m/N\ge\eta$. Conversely,
if $n\Phi(n)>\eta$ for some $\eta>0$ and infinitely many $n$, put
$N=\lceil(1+\sqrt2)n/\eta\rceil$. Then $\Phi(n)>\eta/n\ge(1+\sqrt2)/N$,
so $M(N)/N\ge n/N$, which stays
bounded away from zero. Thus \cite{Speciel2026} gives $M(N)=o(N)$.
Our construction gives the following lower bound.

\begin{corollary}\label{cor:grid}
As $N\to\infty$,
\[
 M(N)\ge N^{2/3}\exp\!\left(-O\!\left(\sqrt{\log N\,\log\log N}\right)\right).
\]
\end{corollary}
\begin{proof}
Put $n=M(N)+1$. We have $n\ge3$ since any two points are admissible.
Moreover, $n\to\infty$ with $N$. Indeed, for each fixed $m\ge3$ we have
$\Phi(m)>0$, so~\eqref{eq:grid-comparison} gives $M(N)\ge m$ for all
sufficiently large $N$.

Since $M(N)<n$, the contrapositive of the first implication
in~\eqref{eq:grid-comparison} gives $\Phi(n)\le(1+\sqrt2)/N$.
Combining this with Theorem~\ref{thm:main} and taking logarithms yields
\[
 \log N\le \tfrac32\log n+O\!\left(\sqrt{\log n\,\log\log n}\right).
\]
Each vertical grid line contains at most two points of an admissible
set, so $n\le2(N+1)+1$. We may therefore replace $n$ by $N$ in the
error term. Since $\log n=\log M(N)+O(1)$, we obtain
\[
 \log M(N)\ge \tfrac23\log N-O\!\left(\sqrt{\log N\,\log\log N}\right),
\]
which gives the result on exponentiating.
\end{proof}

\section{Further remarks and open problems}\label{sec:final-remarks}

\subsection{The exponent for three points}
Estimate~\eqref{eq:restricted} uses the special set $X$. For arbitrary
point sets, Speciel's bound $\Phi(n)=o(1/n)$ \cite{Speciel2026} leaves
open the following question.

\begin{problem}\label{prob:power}
Does $\Phi(n)=O(n^{-1-c})$ hold for some fixed $c>0$?
\end{problem}

Theorem~\ref{thm:main} forces $c\le1/2$. In particular, it would be
interesting to decide whether $\Phi(n)=n^{-3/2+o(1)}$.

\subsection{Covering the convex hull}
Bang's solution \cite{Bang} of Tarski's plank problem \cite{Tarski1932}
gives another description of $\Phi_k(P)$. For nonempty $Q\subseteq P$,
let $\tau(Q)$ be the infimum of the sums of widths of finitely many
strips covering $\operatorname{conv}Q$. If the hull has nonempty
interior, Bang's theorem bounds each sum below by the minimum width of
the hull, attained by a single strip. If $Q$ is collinear, a strip of
width zero suffices. Since a strip contains $Q$ exactly when it contains
its convex hull, we have
\[
        \Phi_k(P)=\min_{\substack{Q\subseteq P\\ |Q|=k}}\tau(Q).
\]
Covering the hull is essential. The points alone can be covered by
strips of arbitrarily small total width.

\subsection{How many points can one strip contain?}
Conjecture~2 of Cohen, Pohoata and Zakharov \cite[\S7]{CPZ} concerns
areas of convex hulls. Their discussion after (7.1) leads to the
following question about strips.

\begin{problem}[Cohen--Pohoata--Zakharov, 2023]\label{prob:fixed}
For every fixed integer $k\ge4$, is it true that
\[
                  \Phi_k(n)=o(1/n)\qquad(n\to\infty)\,?
\]
\end{problem}

The case $k=3$ follows from \cite[Theorem~1]{Speciel2026}. We can also
fix the width. Let $B(n)$ be the least integer such that some set of
$n$ points in the unit square has at most $B(n)$ points in every strip
of width $1/n$.

\begin{problem}[Bourgain, 2013]\label{prob:bourgain}
Is $B(n)=O(1)$ as $n\to\infty$?
\end{problem}

Bourgain posed this question to Varj\'u in Jerusalem in December 2013
in connection with uniformly bounded spherical harmonics
\cite[p.~957]{VarjuBourgain}. Varj\'u uses a $1/n$-neighbourhood of a
line. This gives the same question since a strip of width $2/n$ is the
union of two strips of width $1/n$. See also \cite[\S7, Question~3]{CPZ}.

The distinction between all $n$ and a subsequence matters here. We have
\[
 B(n)\longrightarrow\infty
 \quad\Longleftrightarrow\quad
 \Phi_k(n)=o(1/n)\quad\text{for every fixed }k\ge3.
\]
Indeed, if $B(n)\le C$ for a fixed integer $C\ge2$ and infinitely many
$n>C$, take a set realizing $B(n)$ for each such $n$. Its minimum
width for $C+1$ points is attained and exceeds $1/n$, so
$\Phi_{C+1}(n)>1/n$. Conversely, if $\Phi_k(n)>c/n$ for a fixed $k\ge3$, some
$c>0$ and infinitely many $n$, choose a set witnessing this strict
inequality for each such $n$. Divide any strip of width $1/n$ into
$\lceil 2/c\rceil$ equal strips. Each has width less than $c/n$ and
contains at most $k-1$ points. Hence $B(n)\le(k-1)\lceil 2/c\rceil$
along this subsequence.

Carbery and Demeter--Zhang \cite{Carbery,DemeterZhang} give the bound
$B(n)=O(\log n/\log\log n)$.
To see the change of scale, set $k=\lceil 2\log n/\log\log n\rceil$
for large $n$. Since $2\le k\le\sqrt n$, Carbery's Theorem~2 gives
$\Omega(kn^{1-1/k})$ lattice
points, counted with multiplicity, in $\{1,\ldots,n\}^2$ with at most
$k$ in any tube of radius one. Since $kn^{-1/k}\ge k/\sqrt{\log n}\to\infty$,
we may retain $n$ of them. Move each by less than $1/4$ within $[0,n]^2$
to make them distinct. If a strip of width one contains any of the
new points, widening it by $1/4$ on each side covers their original
positions. Its new width is $3/2<2$, so the original strip contains at
most $k$ new points. Scaling by $1/n$
gives the claim. Whether $B(n)$ is bounded remains open.

\section*{Acknowledgments}
The authors thank J\'ozsef Beck for clarifying the status of the bound
announced in his 2002 seminar.

\section*{AI involvement in this research}
OpenAI Codex was used to develop the digit construction and
its extension to a single sequence, to explore and simplify the proofs,
to check the estimates and to draft and revise the manuscript and its figures.

\printbibliography
\end{document}